\documentclass[12pt]{amsart}
\usepackage[english]{babel}
\usepackage{amsmath, amssymb, amsthm}
\usepackage{enumitem}
\usepackage{geometry}
\usepackage[thinlines]{easytable}
\usepackage{thmtools}
\usepackage[pagebackref=true]{hyperref}
\usepackage{cleveref}

\theoremstyle{plain}
\newtheorem{theorem}{Theorem}[section]
\newtheorem{proposition}[theorem]{Proposition}
\newtheorem{lemma}[theorem]{Lemma}

\newtheorem{problem}{Problem}
\theoremstyle{definition}

\newtheorem{remark}[theorem]{Remark}
\newtheorem{example}[theorem]{Example}

\let\Re\relax
\DeclareMathOperator{\Re}{Re}
\newcommand{\C}{\mathbb{C}}
\newcommand{\R}{\mathbb{R}}
\newcommand{\Q}{\mathbb{Q}}
\newcommand{\Z}{\mathbb{Z}}
\newcommand{\N}{\mathbb{N}}
\DeclareMathOperator{\rep}{rep}
\DeclareMathOperator{\val}{val}

\title{Counting representations in a rational base with unbounded digits}
\author{Mikul\'{a}\v{s} Zindulka}
\address{Faculty of Information Technology, Czech Technical University in Prague, Th\'{a}kurova 9, 160 00 Prague 6, Czech Republic}
\address{Department of Mathematics, University of Hong Kong, Pokfulam, Hong Kong}
\email{zinmik2@gmail.com}
\date{\today}

\begin{document}

\begin{abstract}
In this paper, we study representations in a rational base $\frac{p}{q} > 1$ with unbounded digits. We prove that if $\frac{p}{q} < 2$, then the range of the representation-counting function is the entire set of positive integers. On the other hand, if $\frac{p}{q} \geq 2$, then the range is a subset of positive integers that is sparse in a suitable sense (in particular of natural density $0$).
\end{abstract}

\maketitle

\section{Introduction}
\label{sec:intro}

Numeration systems allow representing positive integers $n$ as linear combinations of elements from a fixed base sequence. Two properties are often required of the system: that there exists a representation of every $n$ (the system is \emph{complete}) and that the representation is unique (the system is \emph{unambiguous}). For an integer $m\geq 2$, the canonical \emph{base-$m$ representation} of $n$ is $n = \sum_{i=0}^j a_im^i$, where $a_i \in \{0,1,\dots,m-1\}$, $a_j\neq 0$. If we allow digits from a larger set $\{0,1,\dots,k\}$ for some $k \geq m$, then there is generally more than one way of expressing a given $n$, and we define $b_m(k,n)$ as the number of these representations. For example, the \emph{hyperbinary representation} is a representation of $n$ as a sum of powers of $2$, each power used at most twice. Every positive rational number appears exactly once as the fraction $b_2(2,n)/b_2(2,n+1)$ \cite{CW00}. Some properties of these functions in the case $m=2$, especially recurrences and asymptotics, were systematically investigated in \cite{Rez90}. Analogous functions in the more general setting of a base sequence $(G_n)$ satisfying a linear recurrence were considered in \cite{DST99}. Various open problems concerning the functions $b_m(k,n)$ were recently solved by Coons \cite{Coo26}.

By letting $k$ go to infinity, one obtains base-$m$ representations with unbounded digits, called \emph{$m$-ary partitions}. The function $b_m(n)$ counting the number of these representations satisfies the recurrences
\begin{align*}
	b_m(mn)& = b_m(mn+1) = \dots = b_m(mn+m-1),\\
	b_m(mn)& = b_m(mn-1)+b_m(n)
\end{align*}
with $b_m(0)=1$. Mahler \cite{Mah40} proved an asymptotic formula for $b_m(n)$. His result immediately implies
\begin{align}
\label{eq:M1}
	\log b_m(mn) = &\frac{1}{2\log m}\left(\log\frac{n}{\log n}\right)^2+\left(\frac{1}{2}+\frac{1}{\log m}+\frac{\log\log m}{\log m}\right)\log n\\
\nonumber
	&-\left(1+\frac{\log\log m}{\log m}\right)\log\log n+O(1),
\end{align}
as noted by de Bruijn \cite{Deb48}, who further analyzed the structure of the $O(1)$ error term. Coons, Kristensen, and Laursen \cite{CKL25} built on de Bruijn's work to prove an asymptotic formula for the number of partitions of $n$ with parts in the Fibonacci sequence, and more generally in a linearly recurrent sequence.

Let us note that $m$-ary partitions are also interesting from the point of view of automatic and regular sequences \cite{AS03}. By a theorem of Andrews, Fraenkel, and Sellers \cite{AFS15}, there is a connection between canonical base-$m$ representations and $m$-ary partitions: if $n = \sum_{i=0}^j a_im^i$, where $a_i \in \{0,1,\dots,m-1\}$, then
\[
	b_m(n) \equiv \prod_{i=1}^j (a_i+1) \pmod{m}.
\]
\.{Z}mija \cite{Zmi20} brought attention to the fact that this was discovered independently in an earlier work of Alkauskas \cite{Alk99}. We see from the congruence above that $b_m(n) \pmod{m}$ can be computed by successively reading the digits of $n$ in base $m$, which essentially shows that the sequence $(b_m(n) \pmod{m})_{n=0}^{\infty}$ is $m$-automatic. The previously defined sequences $(b_m(k,n))_{n=0}^{\infty}$ are $m$-regular as explained in \cite{Coo26,DST99}. However, it follows from the asymptotic formula that $b_m(n)$ has super-polynomial growth, and $(b_m(n))_{n=0}^{\infty}$ itself is therefore not $m$-regular by \cite[Theorem 2.10]{AS92}. Even more generally, one can consider the $A$-partition function $p_A(n)$, where $A$ is a multiset \cite{Gaj22,GMU25}. Then $p_A(n)$ has super-polynomial growth as soon as $|A| = \infty$ \cite{CW12}.

The definition of $m$-ary partitions was extended to an arbitrary base $\beta \in \C$ in \cite{KZ24}. By a representation of $\alpha \in \C$ in base $\beta \in \C$ with unbounded digits, we mean an expression of $\alpha$ of the form
\[
	\alpha = a_j\beta^j+a_{j-1}\beta^{j-1}+\dots+a_1\beta+a_0,
\]
where $j \in \N_0$ and $a_i \in \N_0$ for $0 \leq i \leq j$. Every representation corresponds to a polynomial $P(X) \in \N_0[X]$ such that $\alpha = P(\beta)$, and two representations are considered to be the same if the corresponding polynomials are equal. We define $b_\beta(\alpha)$ to be the number of representations of $\alpha$. If $\beta = m$, where $m\geq 2$ is an integer, then we recover the concept of $m$-ary partition. Thus, representations with unbounded digits may also be called \emph{partitions in base $\beta$} or \emph{generalized $m$-ary partitions}, and $b_\beta(\alpha)$ the associated \emph{partition function}.

It can happen for some $\beta$ that there exists an $\alpha$ with infinitely many representations, in which case $b_\beta(\alpha) = \infty$. Dubickas \cite[Theorem 1.3]{Dub24} found a characterization of such $\beta \in \C$: $b_\beta(\alpha)<\infty$ for every $\alpha \in \C$ if and only if either $\beta$ is transcendental or $\beta$ is an algebraic number of degree $d$ over $\Q$ such that at least one of its conjugates $\beta_1, \dots, \beta_d$ is a real number in the interval $(1,\infty)$. The case $d = 2$ was previously established in \cite[Theorem 1]{KZ24}.

Tautologically, $b_\beta(\alpha) \geq 1$ if and only if $\alpha \in \N_0[\beta]$, so it is natural to restrict the domain of $b_\beta(\alpha)$ to $\N_0[\beta]$. What can we say about the range of $b_\beta(\alpha)$? It turns out that some quadratic integers $\beta$ have the following property:
\begin{description}
	\item For every $n \in \N$, there exists $\alpha \in \N_0[\beta]$ such that $b_\beta(\alpha) = n$.
\end{description}
In other words, the range, which we denote by $b_\beta\left(\N_0[\beta]\right)$, equals the entire set $\N$. This is quite surprising in view of the super-polynomial growth of $b_m(n)$. The following sufficient condition was found in \cite[Theorem 2]{KZ24}: Let $\beta$ be a quadratic integer with conjugate $\beta'$ such that $\beta > 1$ and $\beta' > 1$. If $\beta < 2$ or $\beta' < 2$, then $b_\beta\left(\N_0[\beta]\right) = \N$. Completing the classification of the quadratic integers $\beta$ with this property is an open problem.

In this paper, we solve an analogous problem in degree $1$, i.e., when $\beta = \frac{p}{q}$ is a rational number. The systematic study of rational base numeration systems was initiated by Akiyama, Frougny, and Sakarovitch in \cite{AFS08}. Our main theorem is the following dichotomy.

\begin{theorem}
\label{thm:main}
Let $\beta = \frac{p}{q}$, where $p, q \in \Z$, $p > q \geq 1$, and $\gcd(p,q) = 1$.
\begin{enumerate}[label={\arabic*.}]
\item If $\beta < 2$, then $b_\beta(q\beta^j) = j+1$ for every $j \in \N_0$. In particular, $b_\beta\left(\N_0[\beta]\right) = \N$.
\item If $\beta \geq 2$, then
\[
	\log\#\left(b_\beta\left(\N_0[\beta]\right)\cap [1,x]\right) \leq (\log p)\sqrt{\frac{2\log x}{\log\lfloor\beta\rfloor}}+O_\beta(\log\log x).
\]
\end{enumerate}
\end{theorem}
\begin{proof}
The case $\beta < 2$ will be proved in \Cref{prop:main1} and the case $\beta \geq 2$ in \Cref{prop:main2}.
\end{proof}
\Cref{thm:main} shows that if $\beta \geq 2$, then for every real $r > 0$, we have
\[
	\lim_{x \to \infty}\frac{\#\left(b_\beta\left(\N_0[\beta]\right)\cap [1,x]\right)}{x^r} = 0.
\]
In this sense, $b_\beta\left(\N_0[\beta]\right)$ is a sparse subset of $\N$ (in particular of natural density $0$).

The rest of the paper is organized as follows. \Cref{sec:prelim} contains preliminaries. Some basic properties of $b_\beta(\alpha)$ are established in \Cref{sec:par}, a unique representation of elements $\alpha \in \N_0[\beta]$ for a rational $\beta > 1$ is described in \Cref{sec:rep}, and the main theorem is proved in \Cref{sec:range}. Some open problems are listed at the end.

\section*{Acknowledgements}
I would like to thank Krystian Gajdzica for a careful reading of an earlier version of this manuscript and Maciej Ulas for suggesting Problem \ref{prob:P3}.

\section{Preliminaries}
\label{sec:prelim}

Let $\Sigma$ be a set of symbols. If $\Sigma$ is finite, then it is called an \emph{alphabet}. In this paper, $\Sigma$ is always a subset of $\N_0$ but often infinite. If $k \in \N$, then we let $\Sigma_k = \{0,1,\dots,k-1\}$. A finite sequence $w$ of elements of $\Sigma$ is called a \emph{word}. The symbol $\epsilon$ denotes the \emph{empty word}. The set of all words on $\Sigma$ is denoted by $\Sigma^*$. The \emph{length} of a word $w$ is the number of symbols in $w$ and is denoted by $|w|$. The concatenation of two words $u$ and $v$ is the word $uv$. A word $u$ is called a \emph{prefix} of a word $w$ if there exists a word $v$ such that $w = uv$. Similarly, $v$ is called a \emph{suffix} of $w$ if there exists a word $u$ such that $w = uv$. A subset of $\Sigma^*$ is called a \emph{language} on $\Sigma$. A language $L$ is called \emph{prefix-closed}, respectively \emph{suffix-closed}, if it contains the prefixes, respectively the suffixes, of all the words in $L$. If $L_1$ and $L_2$ are languages over $\Sigma$, then we let $L_1L_2 = \{uv:u\in L_1, v \in L_2\}$.

We mention regular and context-free languages in \Cref{rem:reg}. The definitions are too complicated to be properly stated here, see for example \cite[p. 8, p. 144]{AS03}.

Let $S$ be a semiring. A \emph{numeration system} for $S$ is a triple $(U,D,R)$, where $U = (u_i)_{i=0}^{\infty}$ is an infinite sequence of elements of $S$, $D \subseteq S$ and $R \subseteq D^*$. Here $U$ is called the \emph{base sequence}, $D$ is the \emph{digit set}, and $R$ is the set of \emph{valid representations}. A word $w = (a_j,a_{j-1},\dots,a_1,a_0) \in R$ is a \emph{representation} of $\alpha \in S$ if $\alpha = \sum_{i=0}^j a_iu_i$, where the empty word $\epsilon$ is understood to be a representation of $0$.

\section{The representation-counting function}
\label{sec:par}

Representations with unbounded digits are words in a suitable language. There is ambiguity when words are written simply as strings of symbols -- for example, it is not clear whether $w = 11$ is supposed to be a representation of $\alpha = 11$ or $\alpha = \beta+1$. For that reason, we will write words as sequences $w = (a_j,a_{j-1},\dots,a_1,a_0)$, where the individual symbols are separated by commas. To avoid the leading-zeros problem, the leading digit in a valid representation is not allowed to be zero. Formally, these are representations in the numeration system $(U_\beta,D,R)$ for $S_\beta = \N_0[\beta]$, where $U_\beta = \left((p/q)^i\right)_{i=0}^{\infty}$, $D = \N_0$ and $R = \{\epsilon\}\cup \N\N_0^*$.

Let $\beta \in \R$, $\beta > 1$. The set $\N_0[\beta]$
is a well-ordered subset of $\R$ and does not have any limit points in $\R$. This is a consequence of the fact that
\[
	S_\beta(M) = \left\{\alpha \in \N_0[\beta]:\alpha\leq M\right\}
\]
is a finite set for every $M \geq 0$. Indeed, if $w = (a_j,a_{j-1},\dots,a_0)$ with $a_j \neq 0$ is a representation of $\alpha \in S_\beta(M)$, then $\beta^j \leq M$ and $a_k \leq a_k\beta^k \leq M$ for every $0 \leq k \leq j$. There are only finitely many choices for $w$, hence also for $\alpha$.

We define the generating function
\[
	F_\beta(s) = \sum_{\alpha \in \N_0[\beta]}b_\beta(\alpha)e^{-s\alpha},
\]
where $s\in\C$, $\Re(s)>0$. The definition should be understood as follows. The elements of $\N_0[\beta]$ can be ordered into a sequence $(\alpha_n)_{n=0}^{\infty}$. Then we let
\[
	\sum_{\alpha \in \N_0[\beta]}b_\beta(\alpha)e^{-s\alpha} = \sum_{n=0}^{\infty}b_\beta(\alpha_n)e^{-s\alpha_n}.
\]
If $\beta \in \R$, $\beta > 1$, then
\begin{equation}
\label{eq:F}
	F_\beta(s) = \sum_{\alpha \in \N_0[\beta]}b_\beta(\alpha)e^{-s\alpha} = \prod_{i=0}^{\infty}\frac{1}{1-e^{-s\beta^i}}.
\end{equation}
This is implicitly used in \cite{Deb48}; the proof is a routine application of techniques from analysis. The series and the product converge absolutely for $\Re(s)>0$.

From now on, let $\beta \in \Q$, $\beta = \frac{p}{q}$, where $p, q \in \Z$, $q \geq 1$, $\gcd(p,q) = 1$. We know exactly for which $\beta$ there exists $\alpha$ such that $b_\beta(\alpha) = \infty$ by the finiteness theorem for representations with unbounded digits mentioned in the introduction. This particular case, when $\beta$ is algebraic of degree $1$, is of course much easier than the general one and was made as a separate observation in \cite[p. 1--2]{Dub24}. We repeat it here for the sake of completeness.

\begin{lemma}
\label{lem:fin}
We have $b_{\beta}(\alpha) < \infty$ for every $\alpha \in \Q$ if and only if $\beta > 1$.
\end{lemma}
\begin{proof}
If $\beta > 1$ and $\alpha = \sum_{i=0}^j a_i\beta^i$ with $a_j \neq 0$, then $\beta^j \leq \alpha$, hence $j$ is bounded. If $0 \leq k \leq j$, then $a_k \leq a_k\beta^k \leq \alpha$, hence every digit is bounded. It follows that a given $\alpha \in \Q$ has only finitely many representations $w = (a_j,a_{j-1},\dots,a_0)$.

Next, assume $\beta\leq 1$. If $\beta<1$, then for every $j \in \N_0$, we have
\[
	\sum_{i=1}^j (q-p)\beta^i+q\beta^{j+1} = (q-p)\beta\frac{1-\beta^j}{1-\beta}+q\beta^{j+1} = (q-p)\frac{\beta}{1-\beta} = p,
\]
and the left-hand side equals $p$ also for $\beta=1$. This shows that $\alpha = p$ has infinitely many representations.
\end{proof}

\begin{proposition}
\label{prop:rec}
If $\beta > 1$, then the generating function $F_\beta(s)$ satisfies the functional equation
\[
	F_\beta(sp) = \left(1-e^{-sq}\right)F_\beta(sq).
\]
For $\alpha \in \Q$, we have
\[
	b_{\beta}(p\alpha) = b_{\beta}(p\alpha-1)+b_{\beta}(q\alpha).
\]
\end{proposition}
\begin{proof}
The generating function is equal to the infinite product in \eqref{eq:F}. We get
\[
	F_\beta(sp) = \prod_{i=0}^{\infty}\frac{1}{1-\exp\left(-sp\cdot\frac{p^i}{q^i}\right)} = \prod_{i=0}^{\infty}\frac{1}{1-\exp\left(-sq\cdot\frac{p^{i+1}}{q^{i+1}}\right)} = \left(1-e^{-sq}\right)F_\beta(sq).
\]
The second formula follows by comparing the coefficients of $\exp(-sqp\alpha)$ on both sides.
\end{proof}
Every element of $\N_0[\beta]$ is of the form $\frac{n}{q^t}$ for some $n, t \in \N_0$. An alternative way of writing the relation in \Cref{prop:rec} is
\[
	b_{\beta}\left(\frac{n}{q^t}\right) = \begin{cases}
		b_{\beta}\left(\frac{n}{q^t}-1\right)&\text{if $p \nmid n$,}\\
		b_{\beta}\left(\frac{n}{q^t}-1\right)+b_{\beta}\left(\frac{qn/p}{q^t}\right)&\text{if $p \mid n$.}
	\end{cases}
\]
For $q = 1$, we recover the recurrences for the $p$-ary partition function.

It can happen that $b_\beta\left(\frac{n}{q^t}\right) = 0$ for some $n$ and $t$. However, for a fixed $t$, there will be only finitely many of these exceptions.

\begin{proposition}
\label{prop:zero}
Let $\beta > 1$. For every $t \in \N_0$, there exists $n_t \in \N_0$ (depending on $p$, $q$, and $t$) such that $b_\beta\left(\frac{n}{q^t}\right)\geq 1$ for every $n \geq n_t$. On the other hand, if $q \nmid n$ and $n < p^t$, then $b_\beta\left(\frac{n}{q^t}\right) = 0$.
\end{proposition}
\begin{proof}
We prove the first part of the proposition by induction on $t$. For $t = 0$, the value $n_0 = 0$ works (every $n \in \N_0$ has at least the trivial representation).

Next we assume the statement for $t-1$ and prove it for $t$. If $u \geq n_{t-1}$, then
\[
	b_\beta\left(\frac{up}{q^t}\right) = b_\beta\left(\frac{up}{q^t}-1\right)+b_\beta\left(\frac{u}{q^{t-1}}\right) \geq b_\beta\left(\frac{u}{q^{t-1}}\right) \geq 1.
\]
Thus, for every $u \geq n_{t-1}$ and $v \in \N_0$, we have
\[
	b_\beta\left(\frac{up+vq^t}{q^t}\right) \geq b_\beta\left(\frac{up}{q^t}\right) \geq 1.
\]
Since $p$ and $q^t$ are coprime, there exists $n_t$ such that every $n \geq n_t$ can be expressed in the form $n = up+vq^t$, where $u,v \in \Z$, $u \geq n_{t-1}$, and $v \geq 0$.

To prove the second part of the proposition, we note that if $\frac{n}{q^t}$ with $q \nmid n$ has a representation $w = (a_j,a_{j-1},\dots,a_0)$ with $a_j \neq 0$, then $j \geq t$ and
\[
	\frac{n}{q^t} \geq a_j\left(\frac{p}{q}\right)^j \geq \left(\frac{p}{q}\right)^t,
\]
hence $n \geq p^t$.
\end{proof}

\begin{example}
\label{ex:b32}
Let $\beta = \frac{3}{2}$. The values of $b_\beta(\alpha)$ for the first few rational numbers $\alpha$ such that $b_\beta(\alpha) > 0$ are shown in \Cref{tab:b32}.
\begin{table}[ht]
\centering
	\begin{TAB}[6pt]{|l|c|c|c|c|c|c|c|c|c|c|c|c|c|c|c|c|c|c|}{|c|c|}
	$\alpha$&$0$&$1$&$\frac{3}{2}$&$2$&$\frac{9}{4}$&$\frac{5}{2}$&$3$&$\frac{13}{4}$&$\frac{27}{8}$&$\frac{7}{2}$&$\frac{15}{4}$&$4$&$\frac{17}{4}$&$\frac{35}{8}$&$\frac{9}{2}$&$\frac{19}{4}$&$\frac{39}{8}$&$5$\\
	$b_\beta(\alpha)$&$1$&$1$&$1$&$1$&$1$&$1$&$2$&$1$&$1$&$1$&$1$&$2$&$1$&$1$&$3$&$1$&$1$&$2$\\
	\end{TAB}
	\caption{Partition function values for $\beta = \frac{3}{2}$.}
	\label{tab:b32}
\end{table}
\end{example}

\section{A rational base numeration system}
\label{sec:rep}

In this section, we discuss representations of elements $\alpha \in \N_0[\beta]$ with digits in the alphabet $\Sigma_p = \{0,1,\dots,p-1\}$.

If $N \in \N$, then the representation of $N$ can be computed by the following algorithm. Let $N_0 = N$ and for $i \geq 0$, let
\[
	qN_i = pN_{i+1}+qa_i,
\]
where $a_i \in \{0,1,\dots,p-1\}$. Since $N_{i+1} < N_i$, there exists $j$ such that $N_{j+1} = 0$. The representation of $N$ is
\[
	N = \sum_{i=0}^j a_i\left(\frac{p}{q}\right)^i.
\]
This algorithm is similar to the Modified Division algorithm in \cite[p. 62]{AFS08}, which outputs a representation of the form
\[
	N = \sum_{i=0}^j \frac{a_i}{q}\left(\frac{p}{q}\right)^i.
\]
These two types of representations and the connection between them are described in \cite{FK12}, where the first type is called a \emph{$\frac{p}{q}$-representation} and the second a \emph{$\frac{1}{q}\frac{p}{q}$-representation}.

\begin{proposition}
\label{prop:rep}
If $\beta>1$, then every $\alpha \in \N_0[\beta]$ has a unique representation in the numeration system $(U_\beta,\Sigma_p,R_p)$, where $U_\beta = \left((p/q)^i\right)_{i=0}^\infty$, $\Sigma_p = \{0,1,\dots,p-1\}$, and $R_p = \{\epsilon\}\cup\left(\Sigma_p\setminus\{0\}\right)\Sigma_p^*$.
\end{proposition}
\begin{proof}
Let $\alpha \in \N_0[\beta]$ be given by $\alpha = P(\beta)$, where $P \in \N_0[X]$ is a polynomial of degree $d$.

First, we prove existence of representation by induction on $d$. If $P = 0$ is the zero polynomial, then $\alpha$ is represented as the empty string $\epsilon$. If $d = 0$, then $\alpha \in \N$ has a representation by the algorithm above. Let $d \geq 1$ and assume that there exists a representation of elements in $\N_0[\beta]$ given by a polynomial of degree $< d$. We have
\[
	P(X) = c_dX^d+c_{d-1}X^{d-1}+\dots+c_1X+c_0,
\]
where $c_i \in \N_0$ for $0 \leq i \leq d$ and $c_d \neq 0$. There exists $a_0 \in \Sigma_p$ such that $p \mid (c_0-a_0)$. Let
\[
	P_1(X) = c_dX^{d-1}+c_{d-1}X^{d-2}+\dots+c_1+q\cdot\frac{c_0-a_0}{p},
\]
so that $P(\beta) = \beta P_1(\beta)+a_0$. By induction assumption, there exists a representation $w$ of $P_1(\beta)$, and then $wa_0$ is a representation of $P(\beta) = \alpha$.

Secondly, we prove uniqueness. Assume that $\alpha$ has two different representations $a_ja_{j-1}\dots a_0$ and $a_k'a_{k-1}'\dots a_0'$, where $j \geq k$. We set $a_i' = 0$ for $k+1 \leq i \leq j$. If $0 \leq i_0 \leq j$ is the smallest index such that $a_{i_0} \neq a_{i_0}'$, then
\[
	\sum_{i=i_0+1}^j \left(a_i-a_i'\right)\beta^{i-i_0}+\left(a_{i_0}-a_{i_0}'\right) = 0.
\]
Multiplying the equality by $q^{j-i_0}$, we obtain
\[
	\sum_{i=i_0+1}^j \left(a_i-a_i'\right)p^{i-i_0}q^{j-i}+\left(a_{i_0}-a_{i_0}'\right)q^{j-i_0} = 0,
\]
which implies $p \mid \left(a_{i_0}-a_{i_0}'\right)q^{j-i_0}$, a contradiction.
\end{proof}

We define
\[
	\rep_\beta: \N_0[\beta] \to R_p
\]
to be the map which sends $\alpha$ to its unique representation $w$ in the system $(U_\beta, \Sigma_p, R_p)$ and
\[
	\val_\beta: \N_0^* \to \N_0[\beta]
\]
to be the map which sends a word $w = (a_j,\dots,a_0)$ to $\alpha = \sum_{i=0}^j a_i\beta^i$ and $\epsilon$ to $0$.

\begin{remark}
\label{rem:reg}
Let us briefly discuss the representations in this numeration system in connection with formal languages. The language
\[
	L_\beta = \left\{\rep_\beta(N):N\in\N_0\right\}
\]
consisting of the representations of non-negative integers shares many properties with the language consisting of all $\frac{1}{q}\frac{p}{q}$-representations constructed in \cite{AFS08}. It is prefix-closed but not suffix-closed. It can be shown either by a straightforward application of the pumping lemma \cite[Lemma 4.2.1]{AS03} or analogously as in \cite[Corollary 7]{AFS08} that if $q \neq 1$, then $L_\beta$ is not regular. The pumping lemma for context-free languages can be used to show that $L_\beta$ is not even context-free, as in \cite[Corollary 9]{AFS08}.

On the contrary, the language $R_p$ consisting of the representations of all elements in $\N_0[\beta]$ is of course regular (hence also context-free).
\end{remark}

\section{The range of the partition function}
\label{sec:range}

We introduce a rewriting rule $V_i$ given by $q\beta^i \to p\beta^{i-1}$, where $i \in \N$. More formally, this rule changes one representation $w = (a_j,\dots,a_0)$ such that $a_i \geq q$ into another as follows:
\[
	V_i(w) = \begin{cases}
		(a_j,\dots,a_i-q,a_{i-1}+p,\dots,a_0)&\text{if $1 \leq i < j$, or $i=j$ and $a_j > q$,}\\
		(a_{j-1}+p,a_{j-2},\dots,a_0)&\text{if $i = j$ and $a_j = q$.}		
	\end{cases}
\]
The inverse rule $W_i$ given by $p\beta^i \to q\beta^{i+1}$, where $i \in \N_0$, acts on a representation $w = (a_j,\dots,a_0)$ with $a_i \geq p$ as follows:
\[
	W_i(w) = \begin{cases}
		(a_j,\dots,a_{i+1}+q,a_i-p,\dots,a_0)&\text{if $0 \leq i \leq j-1$,}\\
		(q,a_j-p,a_{j-1},\dots,a_0)&\text{if $i = j$.}
	\end{cases}
\]

\begin{lemma}
\label{lem:rew}
If $\beta>1$, then every representation $w$ of $\alpha \in \N_0[\beta]$ with unbounded digits can be obtained from $\rep_\beta(\alpha)$ by finitely many applications of the rewriting rules $V_i$, where $i \in \N$. In particular, $|w| \leq \left|\rep_\beta(\alpha)\right|$.
\end{lemma}
\begin{proof}
Let $\sigma: \N_0^* \to \N_0$ be the sum of digits function defined for $w = (a_j,\dots,a_0)$ by
\[
	\sigma(w) = \sum_{t=0}^j a_t.
\]
We show that $\rep_\beta(\alpha)$ can be obtained from an arbitrary representation $w = (a_j,\dots,a_0)$ of $\alpha$ by finitely many applications of the inverse rules $W_i$ for $i \in \N_0$. If there exists $0 \leq i \leq j$ such that $a_i \geq p$, then we apply $W_i$ to obtain $w' = W_i(w)$. Now
\[
	\sigma(w') = \sum_{t=0}^j a_t+(q-p) < \sum_{t=0}^j a_t = \sigma(w).
\]
We must eventually reach a word $w''$ to which the rewriting rule is no longer applicable, in other words, every digit of $w''$ is in $\Sigma_p$. It follows that $w'' = \rep_\beta(\alpha)$ by the uniqueness of the representation.
\end{proof}

It is possible to characterize the $\alpha$'s such that $b_\beta(\alpha) = 1$.

\begin{proposition}
\label{prop:b1}
Let $\beta > 1$ and $\alpha \in \N_0[\beta]$. We have $b_\beta(\alpha)=1$ if and only if $\alpha=0$ or $\rep_\beta(\alpha) = (a_j,\dots,a_0)$, where $a_i \in \Sigma_q$ for $1 \leq i \leq j$.
\end{proposition}
\begin{proof}
($\Rightarrow$): Let $\alpha \in \N_0[\beta]\setminus\{0\}$ be such that $b_\beta(\alpha) = 1$ and consider its representation $\rep_\beta(\alpha) = (a_j,\dots,a_0)$. If there exists $1 \leq i \leq j$ such that $a_i \geq q$, then we can apply the rewriting rule $V_i$ given by $q\beta^i \to p\beta^{i-1}$ to obtain another representation of $\alpha$. Thus, we must have $a_i \in \Sigma_q$ for $1 \leq i \leq j$.

($\Leftarrow $): Conversely, let $\rep_\beta(\alpha) = (a_j,\dots,a_0)$, where $a_i \in \Sigma_q$ for $1 \leq i \leq j$. By \Cref{lem:rew}, every representation of $\alpha$ can be obtained from $\rep_\beta(\alpha)$ by repeated application of the rules $V_i$, where $i \in \N$. As these rules cannot be applied, we get $b_\beta(\alpha) = 1$.
\end{proof}

Now we are ready to prove one part of our main theorem.

\begin{proposition}
\label{prop:main1}
If $1 < \beta < 2$, then
\[
	b_\beta(q\beta^j) = j+1
\]
for every $j \in \N_0$. In particular, $b_\beta\left(\N_0[\beta]\right) = \N$.
\end{proposition}
\begin{proof}
We prove the formula by induction. For $j = 0$ we get $b_\beta(q\beta^j) = b_\beta(q) = 1$ from \Cref{prop:b1}. If $j \geq 1$, then
\[
	b_\beta(q\beta^j) = b_\beta(q\beta^j-1)+b_\beta(q\beta^{j-1})
\]
by \Cref{prop:rec}. It remains to show $b_\beta(q\beta^j-1) = 1$. But
\[
	q\beta^j-1 = p\beta^{j-1}-1 = p\beta^{j-1}+\sum_{i=1}^{j-1}\left(p\beta^{i-1}-q\beta^i\right)-1 = \sum_{i=1}^{j-1}(p-q)\beta^i+(p-1),
\]
hence $\rep_\beta(q\beta^j-1) = (a_{j-1},\dots,a_0)$, where $a_i = p-q$ for $1 \leq i \leq j-1$ and $a_0 = p-1$. We have $a_i < q$ for $1 \leq i \leq j-1$ because $\beta < 2$. \Cref{prop:b1} now implies $b_\beta(q\beta^j-1) = 1$.
\end{proof}

The next lemma shows that adding a prefix $v \in \Sigma_q^*$ to $\rep_\beta(\alpha)$ does not change the number of representations of $\alpha$. A corollary is that every $n \in b_\beta\left(\N_0[\beta]\right)$ appears as a value of the function $b_\beta(\alpha)$ infinitely often if $q>1$.

\begin{lemma}
\label{lem:prefix}
Let $\beta > 1$. If $w = (a_j,\dots,a_0) \in \Sigma_p^*$ and $v = (a_k,\dots, a_{j+1}) \in \Sigma_q^*$, then
\[
	b_\beta\left(\val_\beta(vw)\right) = b_\beta\left(\val_\beta(w)\right).
\]
\end{lemma}
\begin{proof}
Let $\alpha_1 = \val_\beta(vw)$ and $\alpha_2 = \val_\beta(w)$. Without loss of generality, we can assume $a_k\neq 0$, so that $\rep_\beta(\alpha_1)=vw$. Let $i_0$ be the largest index $i\leq j$ such that $a_i \neq 0$ if it exists and $i_0=-1$ otherwise. We have $\rep_\beta(\alpha_2)=(a_{i_0},\dots,a_0)$ if $i_0\geq 0$ and $\rep_\beta(\alpha_2) = \epsilon$ if $i_0=-1$. By \Cref{lem:rew}, every representation of $\alpha_1$ is obtained by applying the rewriting rules $V_i$ given by $q\beta^i \to p\beta^{i-1}$, where $i \in \N$, to $vw$. Similarly, every representation of $\alpha_2$ is obtained by applying these rules to $\rep_\beta(\alpha_2)$. Because $a_i < q$ for $j+1 \leq i \leq k$ and $a_i=0$ for $i_0<i\leq j$, only the rules $V_i$ with $1 \leq i \leq i_0$ can be potentially applied to both $vw$ and $\rep_\beta(\alpha_2)$. This shows that the representations of $\alpha_1$ are in one-to-one correspondence with the representations of $\alpha_2$.
\end{proof}

\begin{lemma}
\label{lem:ineq}
Let $\beta_1 = \frac{p_1}{q_1}$ and $\beta_2 = \frac{p_2}{q_2}$, where $p_1, q_1, p_2, q_2 \in \Z$, $p_1 > q_1 \geq 1$, $p_2 > q_2 \geq 1$, and $\gcd(p_1,q_1) = \gcd(p_2,q_2) = 1$. If $\beta_1 \leq \beta_2$, then
\[
	b_{\beta_1}\left(q_1\beta_1^j\right) \leq b_{\beta_2}\left(q_2\beta_2^j\right)
\]
for every $j \in \N_0$.
\end{lemma}
\begin{proof}
Let $w = (a_k, \dots, a_0)$, where $k \in \N_0$, $a_i \in \N_0$ for $0 \leq i \leq k$, and $a_k \neq 0$, be a representation of $q_1\beta_1^j$. We construct a representation of $q_2\beta_2^j$ such that different representations of $q_1\beta_1^j$ correspond to different representations of $q_2\beta_2^j$. By \Cref{lem:rew}, the length of $w$ is less than or equal to the length of $\rep_{\beta_1}\left(q_1\beta_1^j\right)$, hence $k \leq j$. We prefix leading zeros if necessary to obtain
\[
	q_1\beta_1^j = a_j\beta_1^j+a_{j-1}\beta_1^{j-1}+\dots+a_1\beta_1+a_0.
\]

For arbitrary coefficients $c_0, c_1, \dots, c_{j-1} \in \N_0$, we have
\[
	(q_1-q_1c_{j-1})\beta_1^j+\sum_{i=1}^{j-1}(p_1c_i-q_1c_{i-1})\beta_1^i+p_1c_0 = q_1\beta_1^j+\sum_{i=0}^{j-1}\left(p_1c_i\beta_1^i-q_1c_i\beta_1^{i+1}\right) = q_1\beta_1^j.
\]
We choose
\[
	c_i = \frac{1}{p_1\beta_1^i}\sum_{t=0}^i a_t\beta_1^t
\]
for $0 \leq i \leq j-1$ and also set $c_{-1} = 0$. Then
\[
	p_1c_i-q_1c_{i-1} = \frac{1}{\beta_1^i}\left(\sum_{t=0}^i a_t\beta_1^t-\sum_{t=0}^{i-1}a_t\beta_1^t\right) = a_i
\]
for $0 \leq i \leq j-1$, and
\[
	q_1-q_1c_{j-1} = q_1-\frac{1}{\beta_1^j}\sum_{t=0}^{j-1}a_t\beta_1^t = q_1-\frac{1}{\beta_1^j}\left(q_1\beta_1^j-a_j\beta_1^j\right) = a_j.
\]

We claim that the $c_i$'s are integers. Let us prove the claim by induction. We have $c_{-1} = 0$ by definition. Let $0 \leq i \leq j-1$ and assume that $c_{i-1} \in \Z$. Since
\[
	q_1c_{i-1}+a_i = \frac{1}{\beta_1^i}\left(\sum_{t=0}^{i-1}a_t\beta_1^t+a_i\beta_1^i\right) = \frac{1}{\beta_1^i}\left(q_1\beta_1^j-\sum_{t=i}^j a_t\beta_1^t+a_i\beta_1^i\right) = \frac{1}{\beta_1^i}\left(q_1\beta_1^j-\sum_{t=i+1}^j a_t\beta_1^t\right),
\]
we have
\[
	q_1^{j-i}(q_1c_{i-1}+a_i) = \frac{q_1^j}{p_1^i}\left(q_1\frac{p_1^j}{q_1^j}-\sum_{t=i+1}^j a_t\frac{p_1^t}{q_1^t}\right) = q_1p_1^{j-i}-\sum_{t=i+1}^j a_tq_1^{j-t}p_1^{t-i}.
\]
The right-hand side is divisible by $p_1$, which implies $p_1 \mid (q_1c_{i-1}+a_i)$ because $\gcd(p_1,q_1)=1$. It follows that
\[
	c_i = \frac{q_1c_{i-1}+a_i}{p_1}
\]
is an integer.

Next, we construct the corresponding representation of $q_2\beta_2^j$. Let $d_i = p_2c_i-q_2c_{i-1}$ for $0 \leq i \leq j-1$ and $d_j = q_2-q_2c_{j-1}$. We have
\[
	\sum_{i=0}^j d_i\beta_2^i = (q_2-q_2c_{j-1})\beta_2^j+\sum_{i=0}^{j-1}(p_2c_i-q_2c_{i-1})\beta_2^i = q_2\beta_2^j+\sum_{i=0}^{j-1}(p_2c_i\beta_2^i-q_2c_i\beta_2^{i+1}) = q_2\beta_2^j.
\]
The $d_i$'s are non-negative because
\[
	d_i = p_2c_i-q_2c_{i-1} = q_2\left(\beta_2c_i-c_{i-1}\right) \geq q_2\left(\beta_1c_i-c_{i-1}\right) = \frac{q_2}{q_1}a_i \geq 0
\]
for $0 \leq i \leq j-1$, and
\[
	d_j = q_2-q_2c_{j-1} = \frac{q_2}{q_1}(q_1-q_1c_{j-1}) = \frac{q_2}{q_1}a_j \geq 0.
\]
Let $\ell$ be the largest index $i$ such that $d_i \neq 0$, then $(d_{\ell},\dots,d_0)$ is a representation of $q_2\beta_2^j$. The $d_i$'s uniquely determine the $c_i$'s, hence also the $a_i$'s.
\end{proof}

Now we prove the second part of the main theorem.

\begin{proposition}
\label{prop:main2}
If $\beta \geq 2$, then
\[
	\log\#\left(b_\beta\left(\N_0[\beta]\right)\cap [1,x]\right) \leq (\log p)\sqrt{\frac{2\log x}{\log\lfloor\beta\rfloor}}+O_\beta(\log\log x).
\]
\end{proposition}
\begin{proof}
Let $m = \lfloor\beta\rfloor \geq 2$. We have
\begin{equation}
\label{eq:M2}
	\log b_m(n) = \frac{(\log n)^2}{2\log m}+O_m(\log n\log\log n)
\end{equation}
from Mahler's asymptotic formula \eqref{eq:M1}. We claim that there exists a constant $c>0$ and $x_0>1$ such that for every $x\geq x_0$,
\[
	b_m(n)\leq x \Rightarrow \log n \leq \sqrt{2\log m\log x}+c\log\log x.
\]
To prove the claim, we note that if $c_1>2\log m$, then by \eqref{eq:M2} there exists $n_0\in\N$ such that for $n\geq n_0$, the inequality $b_m(n)\leq x$ implies $(\log n)^2 \leq c_1\log x$. Thus,
\[
	\log n\log\log n = O_m\left(\sqrt{\log x}\log\log x\right),
\]
and we obtain
\[
	\frac{(\log n)^2}{2\log m} \leq \log x+O_m\left(\sqrt{\log x}\log\log x\right).
\]
There exists $x_0>1$ such that the last inequality holds also for every $n<n_0$, and the claim follows.

Let $x\geq x_0$ and choose the smallest $j \in \N_0$ such that $b_m(m^j)>x$ ($j$ must be $\geq 1$ because $x_0>1$). Since $b_m(m^{j-1})\leq x$, we have
\begin{equation}
\label{eq:M3}
	j \leq \sqrt{\frac{2\log x}{\log m}}+O_m(\log\log x).
\end{equation}

Suppose that $\alpha \in \N_0[\beta]\setminus\{0\}$ satisfies $b_\beta(\alpha) \leq x$ and let $\rep_\beta(\alpha) = (a_k,\dots,a_0)$, where $a_i \in \Sigma_p$ for $0 \leq i \leq k$. If $k \geq j$ and $a_i \geq q$ for some $i \geq j$, then we apply \Cref{lem:ineq} to $\beta_1 = m$ and $\beta_2 = \beta$ to obtain
\[
	b_\beta(\alpha) \geq b_\beta(q\beta^i) \geq b_\beta(q\beta^j) \geq b_m(m^j) > x,
\]
a contradiction. Thus, $a_i \in \Sigma_q$ for every $j \leq i \leq k$. By \Cref{lem:prefix}, we get
\[
	b_\beta(\alpha) = b_\beta\left(\val_\beta(a_{j-1},\dots,a_0)\right).
\]
We proved that if $\alpha \in \N_0[\beta]$ is such that $b_\beta(\alpha) \leq x$, then there exists $\alpha_1$ of the form $\alpha_1 = \sum_{i=0}^{j-1}a_i\beta^i$, where $a_i \in \Sigma_p$ for $0 \leq i \leq j-1$, with the same number of representations. There are $p^j$ choices for the coefficients $a_i$, and hence
\[
	\#\left(b_\beta\left(\N_0[\beta]\right)\cap [1,x]\right) \leq p^j.
\]
The proposition follows after taking the logarithm and using \eqref{eq:M3}.
\end{proof}

We conclude by listing some open problems. Throughout this paper we were mostly concerned with the set $b_\beta(\N_0[\beta])$. It would be interesting to examine more closely the sequence $(b_\beta(n))_{n=0}^\infty$. We have seen that if $m\geq 2$ is an integer, then the sequence $(b_m(n) \pmod{m})_{n=0}^\infty$ is $m$-automatic. Can something similar hold when $m$ is replaced by $\beta = \frac{p}{q}$? Traditionally, $k$-automatic and $k$-regular sequences are defined for an integer $k\geq 2$, but both notions were generalized for $k > 1$ rational by Rigo and Stipulanti \cite{RS22a,RS22b}.

\begin{problem}
\label{prob:P1}
Is the sequence $(b_\beta(n)\pmod{p})_{n=0}^{\infty}$ $k$-automatic for some $k > 1$?
\end{problem}

The binary partition function $b_2(n)$ is even for $n\geq 2$ but, by a result of Churchhouse \cite{Chu69}, $b_2(n)$ is never divisible by $8$. A conjecture of Alkauskas \cite{Alk99} states that for every $h\in\N$ with $8\nmid h$, there are infinitely many $n$ such that $b_2(n)\equiv 0 \pmod{h}$. \.{Z}mija proved various results in this direction; for example, if $3\leq h\leq m$, then every residue class appears in $(b_m(n) \pmod{h})_{n=0}^{\infty}$ infinitely often \cite[Corollary 3.4]{Zmi20}. Using the recurrence from \Cref{prop:rec}, it is straightforward to prove that if $\beta=\frac{p}{q}\leq 2$, then $b_\beta(n)$ is even for every $n\geq p$. 

\begin{problem}
\label{prob:P2}
Let $h \in \N$ and $r \in \Z$. If $\beta>2$, does there exist infinitely many $n\in\N_0$ such that $b_\beta(n) \equiv r \pmod{h}$? If $1<\beta\leq 2$, does the same hold for every $h$ odd?
\end{problem}

We may also ask whether every residue class appears infinitely often in the set $\{n\pmod{h}:n\in b_\beta(\N_0[\beta])\}$. Of course, if $\beta<2$, then we get this ``for free'' from \Cref{thm:main}.

A related question concerns the $\ell$-adic valuation of $b_\beta(n)$ for a prime $\ell$. In the case of the binary partition function, the $2$-adic valuation satisfies $v_2(b_2(n)) \leq 2$. It is not known whether the $\ell$-adic valuation $v_\ell(b_m(n))$ is unbounded for every prime $\ell$ when $m\geq 3$.

\begin{problem}
\label{prob:P3}
If $\beta\neq 2$, is $v_\ell(b_\beta(n))$ unbounded for $n\in\N$? If $\beta>2$, is $v_\ell(b_\beta(\alpha))$ unbounded for $\alpha\in\N_0[\beta]$?
\end{problem}

Our last problem is motivated by the work on $b_\beta$ for $\beta$ a quadratic integer in \cite{KZ24}.

\begin{problem}
\label{prob:P4}
Characterize the quadratic integers $\beta>1$ such that $b_\beta\left(\N_0[\beta]\right) = \N$.
\end{problem}


\begin{thebibliography}{99}
\bibitem{AFS08}
S. Akiyama, C. Frougny, and J. Sakarovitch, \textit{Powers of rationals modulo 1 and rational base number systems}, Israel J. Math. \textbf{168} (2008), 53--91.

\bibitem{Alk99}
G. Alkauskas, m-nariniai skaidiniai, coursework, Vilnius University, 1999, 1--11, \url{doi.org/10.13140/RG.2.2.23219.12321}.

\bibitem{AS92}
J.-P. Allouche and J. Shallit, \textit{The ring of $k$-regular sequences}, Theoret. Comput. Sci. \textbf{98} (1992), no. 2, 163--197.

\bibitem{AS03}
J.-P. Allouche and J. Shallit, \textit{Automatic sequences. Theory, applications, generalizations}, Cambridge University Press, Cambridge, 2003. xvi+571 pp.

\bibitem{AFS15}
G. E. Andrews, A. S. Fraenkel, and J. A. Sellers, \textit{Characterizing the number of $m$-ary partitions modulo $m$}, Amer. Math. Monthly \textbf{122} (2015), no. 9, 880--885.

\bibitem{CW00}
N. Calkin and H. S. Wilf, \textit{Recounting the rationals}, Amer. Math. Monthly \textbf{107} (2000), no. 4, 360--363.

\bibitem{CW12}
E. Canfield, H. Wilf, \textit{On the growth of restricted integer partition functions}, In: Alladi, K., Garvan, F. (eds) Partitions, q-series, and modular forms. Developments in Mathematics, Springer, New York, NY, vol 23 (2012).

\bibitem{Chu69}
R. F. Churchhouse, \textit{Congruence properties of the binary partition function}, Proc. Camb. Phil. Soc. \textbf{66} (1969), 371--376.

\bibitem{Coo26}
M. Coons, \textit{The Calkin--Wilf problems on $\ell$-ary partition functions}, \url{https://arxiv.org/abs/2611.08109}, 2026.

\bibitem{CKL25}
M. Coons, S. Kristensen, M. L. Laursen, \textit{Asymptotics for partitions over the Fibonacci numbers and related sequences}, Comb. Number Theory \textbf{14} (2025), no. 2, 119--140.

\bibitem{Deb48}
N. G. de Bruijn, \textit{On Mahler's partition problem}, Indag. Math. \textbf{10} (1948), 210--220.

\bibitem{Dub24}
A. Dubickas, \textit{Representations of a number in an arbitrary base with unbounded digits}, Georgian Math. J. \textbf{31} (2024), no. 5, 773--778.

\bibitem{DST99}
J. M. Dumont, N. Sidorov, A. Thomas, \textit{Number of representations related to a linear recurrent basis}, Acta Arith. \textbf{88} (1999), no. 4, 371--396.

\bibitem{FK12}
C. Frougny and K. Klouda, \textit{Rational base number systems for $p$-adic numbers}, RAIRO Theor. Inform. Appl. \textbf{46} (2012), no. 1, 87--106.

\bibitem{Gaj22}
K. Gajdzica, \textit{A note on the restricted partition function $p_{\mathcal{A}}(n,k)$}, Discrete Math. \textbf{345} (2022), no. 9, Paper No. 112943, 16 pp.

\bibitem{GMU25}
K. Gajdzica, P. Miska, and M. Ulas, \textit{On a general approach to Bessenrodt--Ono type inequalities and log-concavity properties}, Ann. Comb. \textbf{29} (2025), no. 1, 211--225.

\bibitem{KZ24}
V. Kala and M. Zindulka, \textit{Partitions into powers of an algebraic number}, Ramanujan J. \textbf{64} (2024), no. 2, 537--551.

\bibitem{Mah40}
K. Mahler, \textit{On a special functional equation}, J. London Math. Soc. \textbf{15} (1940), 115--123.

\bibitem{Rez90}
B. Reznick, \textit{Some binary partition functions}, Analytic Number Theory (Allerton Park, IL, 1989), 451--477. Progr. Math., 85, Birkh\"{a}user Boston, Inc., Boston, MA, 1990.

\bibitem{RS22a}
M. Rigo and M. Stipulanti, \textit{Automatic sequences: from rational bases to trees}, Discrete Math. Theor. Comput. Sci. \textbf{24} (2022), no. 1, Paper No. 25, 26 pp.

\bibitem{RS22b}
M. Rigo and M. Stipulanti, \textit{Revisiting regular sequences in light of rational base numeration systems}, Discrete Math. \textbf{345} (2022), no. 3, Paper No. 112735, 23 pp.

\bibitem{Zmi20}
B. \.{Z}mija, \textit{Recurrence sequences connected with the $m$-ary partition function and their divisibility properties}, J. Number Theory \textbf{211} (2020), 322--370.

\end{thebibliography}
\end{document}